\documentclass[11pt]{article}
\usepackage[T1]{fontenc}
\usepackage{lmodern}
\usepackage[margin=1in]{geometry}
\usepackage{amsmath,amssymb,amsthm,mathtools}
\usepackage{microtype}
\usepackage{tikz}
\usetikzlibrary{arrows.meta,positioning,fit}
\usepackage{indentfirst}
\usepackage[hidelinks]{hyperref}
\hypersetup{pdftitle={Hamilton cycles in tough (P3 union P2 union P1)-free graphs},pdfauthor={Songling Shan, Zachary Warren}}
\allowdisplaybreaks[1]
\newtheorem{theorem}{Theorem}[section]
\newtheorem{conjecture}[theorem]{Conjecture}
\newtheorem{lemma}[theorem]{Lemma}
\newtheorem{claim}{Claim}[section]
\theoremstyle{remark}

\newcommand{\F}{P_3\cup P_2\cup P_1}
\newcommand{\dd}{\mathbin{\dot\cup}}
\title{Hamilton cycles in tough\\$(P_3\cup P_2\cup P_1)$-free graphs}
\author{Songling Shan\footnote{Auburn University, Department of Mathematics and Statistics, Auburn, AL 36849.
        Email: {\tt szs0398@auburn.edu}.   
		Supported in part by NSF grant DMS-2451895.}
	\qquad 
	Zachary Warren\footnote{Auburn University, Department of Mathematics and Statistics, Auburn, AL 36849.
		Email:	{\tt zzw0115@auburn.edu}.
        Supported in part by NSF grant DMS-2451895.}}
\date{}

\begin{document}
\maketitle

\begin{abstract}
Chv\'atal's toughness conjecture asserts that there is a constant $t_0$ such that every $t_0$-tough graph on at least three vertices is Hamiltonian. We prove that every $14$-tough $(P_3\cup P_2\cup P_1)$-free graph on at least three vertices is Hamiltonian. Since $P_3\cup P_2$ is an induced subgraph of $P_3\cup P_2\cup P_1$, this improves Shan's 2021 bound for $(P_3\cup P_2)$-free graphs from $15$ to $14$.

\end{abstract}

\section{Introduction}

Graphs in this paper are finite, undirected, and simple. For a graph $G$, its vertex set and edge set are denoted by $V(G)$ and $E(G)$, respectively. For $X\subseteq V(G)$, set $\overline X=V(G)\setminus X$, let $G[X]$ be the subgraph induced by $X$, and write $G-X=G[\overline X]$. We write $N_G(v)$ and $d_G(v)$ for the neighborhood and degree of a vertex $v$. For $X\subseteq V(G)$, set $N_G(X)=(\bigcup_{x\in X}N_G(x))\setminus X$, $N_G[X]=X\cup N_G(X)$, and $d_G(v,X)=|N_G(v)\cap X|$. The subscript $G$ is omitted when the graph is clear. We use $\delta(G)$, $\alpha(G)$, $\kappa(G)$, and $c(G)$ to denote the minimum degree, independence number, connectivity, and number of components of $G$, respectively. As usual, $\kappa(K_n)=n-1$.

A graph is Hamiltonian if it has a cycle containing all its vertices. Any path containing all the vertices of a graph is called a spanning path, and a graph is Hamiltonian-connected if any two distinct vertices are the endvertices of a spanning path. A matching of a graph is a set of pairwise vertex-disjoint edges. 

For a noncomplete graph $G$, its toughness is $\tau(G)=\min\{|S|/c(G-S): S\subseteq V(G),\ c(G-S)\ge2\}$. The toughness of a complete graph is defined to be infinity. For a real number $t\ge0$, a graph $G$ is $t$-tough if $\tau(G)\ge t$. Chv\'atal introduced toughness in connection with Hamilton cycles and proposed the following conjecture~\cite{Chvatal}.

\begin{conjecture}[Chv\'atal]
There is a constant $t_0$ such that every $t_0$-tough graph on at least three vertices is Hamiltonian.
\end{conjecture}

Bauer, Broersma, and Veldman~\cite{BauerBroersmaVeldman} constructed, for every $\varepsilon>0$, a $(9/4-\varepsilon)$-tough graph with no Hamilton path. Thus, if Chv\'atal's conjecture is true, the constant $t_0$ must be at least $9/4$. The conjecture has nevertheless been verified for several well-studied graph classes, including planar graphs, claw-free graphs, co-comparability graphs, and chordal graphs; see the survey by Bauer, Broersma, and Schmeichel~\cite{Survey}.

One active direction is to forbid a fixed induced subgraph. Given a graph $H$, a graph is $H$-free if it has no induced subgraph isomorphic to $H$. We use $P_k$ for a path on $k$ vertices, and a union of graphs always means their vertex-disjoint union. Broersma, Patel, and Pyatkin~\cite{BroersmaPatelPyatkin} verified Chv\'atal's conjecture for $2P_2$-free graphs. Li, Broersma, and Zhang~\cite{LiBroersmaZhang} proved that every $1$-tough $R$-free graph is Hamiltonian when $R$ is an induced subgraph of $P_4$, $P_3\cup P_1$, or $P_2\cup2P_1$, and identified $P_4\cup P_1$ as the remaining case in their one-forbidden-subgraph characterization. Shan~\cite{ShanP4P1} later proved that every $23$-tough $(P_4\cup P_1)$-free graph is Hamiltonian; Lu, Wu, and Zhou~\cite{LuWuZhou} recently reduced this bound to $7$.

For five-vertex linear forests closer to the present problem, Shan~\cite{Shan} proved that every $15$-tough $(P_3\cup P_2)$-free graph is Hamiltonian. Gao and Shan~\cite{GaoShan} proved the corresponding result for $7$-tough $(P_3\cup2P_1)$-free graphs, and Liu and Tian~\cite{LiuTian} later showed that every $4$-connected, $1$-tough $(P_3\cup2P_1)$-free graph is Hamiltonian. Xu, Li, and Zhou~\cite{XuLiZhou} proved that every $2$-tough $(P_2\cup3P_1)$-free graph is Hamiltonian, and Shan and Tanyel~\cite{ShanTanyel} proved that every $11$-tough $(2P_2\cup P_1)$-free graph is Hamiltonian. As observed by Shan and Tanyel~\cite{ShanTanyel}, after these results Chv\'atal's conjecture is confirmed for $R$-free graphs for every five-vertex linear forest $R$ except $P_5$.

We consider the six-vertex linear forest $P_3\cup P_2\cup P_1$. The graphs $P_3\cup P_2$, $P_3\cup2P_1$, $2P_2\cup P_1$, and $P_2\cup3P_1$ are all induced subgraphs of $P_3\cup P_2\cup P_1$. Our main result is the following.

\begin{theorem}\label{thm:main}
Every $14$-tough $(P_3\cup P_2\cup P_1)$-free graph on at least three vertices is Hamiltonian.
\end{theorem}

The constant $14$ in Theorem~\ref{thm:main} is a sufficient bound and is not asserted to be best possible. Since $P_3 \cup P_2$ is an induced subgraph of $P_3 \cup P_2 \cup P_1$, Theorem~\ref{thm:main} improves the bound in Shan~\cite{Shan} from $15$ to $14$.

Section~\ref{sec:prelim} contains the auxiliary results, including a path-cover lemma and an attachment lemma for complete multipartite subgraphs. Section~\ref{sec:proof} proves Theorem~\ref{thm:main}.

\section{Preliminaries}\label{sec:prelim}

We first state three results used in the proof. The first is due to Bauer, Broersma, van den Heuvel, and Veldman~\cite{BBHV}. The second is the matching case of Theorem~2 of H\"aggkvist and Thomassen~\cite{HT}; their result more generally places a prescribed system of vertex-disjoint paths of total length at most $\kappa(H)-\alpha(H)$ on a Hamilton cycle of $H$. The third is Lemma~2.5 of Gao and Shan~\cite{GaoShan}.

\begin{lemma}[\cite{BBHV}]\label{lem:degree}
Let $t>0$ and let $G$ be a $t$-tough graph on $n\ge3$ vertices. If $\delta(G)>n/(t+1)-1$, then $G$ is Hamiltonian.
\end{lemma}

\begin{lemma}[H\"aggkvist and Thomassen~\cite{HT}, Theorem~2]\label{lem:matching}
Let $H$ be a graph on at least three vertices, and let $M\subseteq E(H)$ be a matching. If $\kappa(H)\ge\alpha(H)+|M|$, then $H$ has a Hamilton cycle containing every edge of $M$.
\end{lemma}

\begin{lemma}[\cite{GaoShan}]\label{lem:hc}
Every $(P_3\cup P_1)$-free graph on at least three vertices with toughness greater than $1$ is Hamiltonian-connected.
\end{lemma}

The set $\overline{N_G[X]}$ consists of the vertices outside $X$ with no neighbor in $X$. Since every edge of $G[X]$ is counted twice in $\sum_{x\in X}d(x)$, while every vertex of $N_G(X)$ is counted at least once, we have
\begin{equation}\label{eq:anti}
|\overline{N[X]}|\ge |V(G)|-|X|-\sum_{x\in X}d(x)+2|E(G[X])|.
\end{equation}

We also record a cycle-extension observation that will be used to insert vertices after a large cycle has been constructed.

\begin{lemma}\label{lem:insert}
Let $C$ be a cycle of a graph $G$, and let $x\in V(G)\setminus V(C)$. If $d_G(x,V(C))\ge\alpha(G)$, then $G$ has a cycle with vertex set $V(C)\cup\{x\}$.
\end{lemma}

\begin{proof}
Orient $C$, and let $N_C(x)^+$ be the set of successors on $C$ of the neighbors of $x$. If a vertex of $N_C(x)^+$ is adjacent to $x$, then $x$ can be inserted between consecutive vertices of $C$. If two vertices of $N_C(x)^+$ are adjacent, say $y^+$ and $z^+$ with predecessors $y$ and $z$ on $C$, then deleting the two edges $yy^+$ and $zz^+$ of $C$ as well as adding $y^+z^+$, $yx$, and $xz$ gives a cycle with vertex set $V(C)\cup\{x\}$. Otherwise, $N_C(x)^+\cup\{x\}$ is an independent set of size $d_G(x,V(C))+1>\alpha(G)$, a contradiction.
\end{proof}

We use the following standard flow terminology. A \emph{network} is a directed graph with a designated source and sink and a nonnegative capacity on each arc. A \emph{flow} assigns a nonnegative value to each arc, not exceeding its capacity, so that inflow equals outflow at every vertex other than the source and sink; its value is the total flow leaving the source. A \emph{source--sink cut} consists of the arcs directed from a vertex set containing the source but not the sink to its complement, and the capacity of such a cut is the sum of the capacities of its arcs. We use the max-flow min-cut theorem of Ford and Fulkerson~\cite{FF}: the maximum value of a source--sink flow equals the minimum capacity of a source--sink cut. When all capacities are integers, a maximum flow may be chosen integral.

The following lemma is a variant of the generalized star-matching lemma of Gao and Shan~\cite[Lemma~2.6]{GaoShan}, in which every partner is matched to a prescribed attachment vertex. We include a proof.

\begin{lemma}\label{lem:partners}
Let $t\ge1$ be an integer, let $G$ be a $t$-tough graph, and let $S$ be a cutset of $G$. Let $D_1,\ldots,D_h$ be the vertex sets of the components of $G-S$. There are $th$ pairwise distinct vertices $x_{i,j}\in S$, $1\le i\le h$ and $1\le j\le t$, and vertices $y_{i,1},\ldots,y_{i,t}\in D_i$ such that $x_{i,j}y_{i,j}\in E(G)$ for all $i$ and $j$. Moreover, for each $i$, every vertex of $D_i$ is equal to $y_{i,j}$ for at most $\lceil t/|D_i|\rceil$ indices $j$. In particular, $y_{i,1},\ldots,y_{i,t}$ are pairwise distinct whenever $|D_i|\ge t$.
\end{lemma}

\begin{proof}
For each $i$, set $c_i=\lceil t/|D_i|\rceil$, so that $c_i\ge1$ and $c_i|D_i|\ge t$. Construct a flow network with source $s$, one node for each $D_i$, the vertices of $G-S$, the vertices of $S$, and sink $t_0$. Give each arc from $s$ to a node of $D_i$ capacity $t$, and give every arc from the node of $D_i$ to a vertex of $D_i$ capacity $c_i$. For each edge from $G-S$ to $S$, add the corresponding arc, directed toward $S$, of capacity $th+1$. Give each arc from a vertex of $S$ to $t_0$ capacity $1$. Figure~\ref{fig:flow} shows one typical branch.

\begin{figure}[ht]
\centering
\begin{tikzpicture}[>=Latex,node distance=1.35cm and 1.55cm,every node/.style={font=\small}]
\node[circle,draw,minimum size=7mm] (s) {$s$};
\node[draw,rounded corners,right=of s,minimum width=10mm,minimum height=7mm] (Di) {$D_i$};
\node[circle,draw,right=of Di,minimum size=7mm] (v) {$v$};
\node[circle,draw,right=of v,minimum size=7mm] (x) {$x$};
\node[circle,draw,right=of x,minimum size=7mm] (t) {$t_0$};
\draw[->] (s) -- node[above] {$t$} (Di);
\draw[->] (Di) -- node[above] {$c_i$} (v);
\draw[->] (v) -- node[above] {$th+1$} (x);
\draw[->] (x) -- node[above] {$1$} (t);
\node[below=2.5mm of v] {$v\in D_i$};
\node[below=2.5mm of x] {$x\in S$};
\end{tikzpicture}
\caption{A typical branch of the network in Lemma~\ref{lem:partners}; the arc $v\to x$ is present exactly when $vx\in E(G)$.}
\label{fig:flow}
\end{figure}
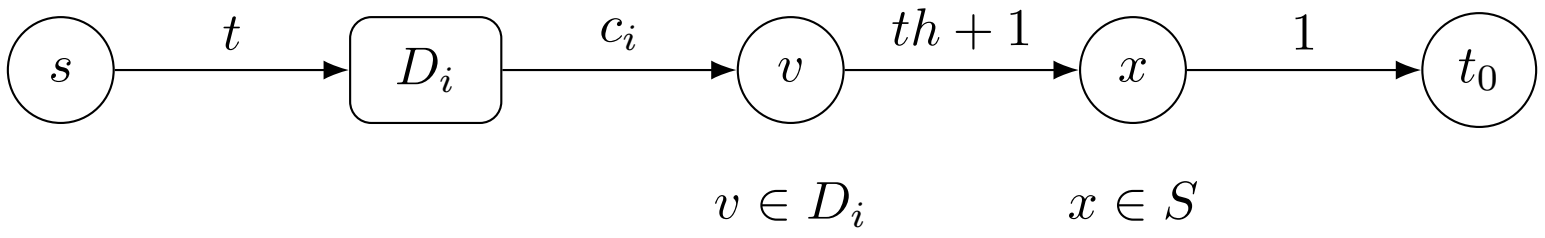

Suppose first that there is a flow of value $th$; we may take it to be integral. It decomposes into $th$ paths, each carrying one unit of flow, of the form $s$, node of $D_i$, $v$, $x$, $t_0$, where $v\in D_i$ and $x\in S$ are adjacent in $G$. Exactly $t$ of these paths pass through the node of $D_i$. List them in any order, and for the $j$th of them let $y_{i,j}=v$ and $x_{i,j}=x$. The vertices $x_{i,j}$ are pairwise distinct because each arc into $t_0$ has capacity $1$. A vertex of $D_i$ equals $y_{i,j}$ for at most $c_i$ indices $j$, by the capacity of the arc entering it. If $|D_i|\ge t$, then $c_i=1$, so $y_{i,1},\ldots,y_{i,t}$ are pairwise distinct.

Suppose now that no flow of value $th$ exists. By the max-flow min-cut theorem, there is a set $A$ of nodes, containing $s$ but not $t_0$, such that the arcs leaving $A$ have total capacity less than $th$. No arc of capacity $th+1$ leaves $A$, so every neighbor in $S$ of a vertex of $A\cap(V(G)\setminus S)$ lies in $A$. Let $I$ be the set of indices $i$ such that the node of $D_i$ and at least one vertex of $D_i$ lie in $A$, and for $i\in I$ set $U_i=A\cap D_i$, which is nonempty.

We bound the capacity of the arcs leaving $A$. For $i\notin I$, either the arc from $s$ to the node of $D_i$ leaves $A$, or all $|D_i|$ arcs from the node of $D_i$ to the vertices of $D_i$ leave $A$. In either case these arcs have total capacity at least $\min\{t,c_i|D_i|\}=t$. For $i\in I$, the arcs from the node of $D_i$ to the vertices of $D_i\setminus U_i$ leave $A$, and they have total capacity $c_i|D_i\setminus U_i|$. Finally, every vertex of $N_G\bigl(\bigcup_{i\in I}U_i\bigr)\cap S$ lies in $A$, so its arc to $t_0$ leaves $A$. All of these arcs are distinct, and therefore
\[
t(h-|I|)+\sum_{i\in I}c_i|D_i\setminus U_i|+\left|N_G\left(\bigcup_{i\in I}U_i\right)\cap S\right|<th.
\]
Since $c_i\ge1$, this gives
\begin{equation}\label{eq:flowcut}
\left|N_G\left(\bigcup_{i\in I}U_i\right)\cap S\right|
+\sum_{i\in I}|D_i\setminus U_i|<t|I|.
\end{equation}
In particular, $I\ne\emptyset$.

Let $X$ consist of the neighbors in $S$ of $\bigcup_{i\in I}U_i$, together with all vertices in $D_i\setminus U_i$ for $i\in I$. By~\eqref{eq:flowcut}, $|X|<t|I|$. Every neighbor of a vertex of $U_i$ lies in $U_i$ or in $X$, so the sets $U_i$, $i\in I$, lie in distinct components of $G-X$. If $|I|\ge2$, then $c(G-X)\ge|I|$ and $|X|<t\cdot c(G-X)$, contradicting $t$-toughness. If $I=\{i\}$, then, since $h\ge2$, some $D_{i'}$ with $i'\ne i$ is disjoint from $X$, and it lies in a component of $G-X$ that does not meet $U_i$. Thus $c(G-X)\ge2$ and $|X|<t<t\cdot c(G-X)$, again contradicting $t$-toughness.
\end{proof}

We call $x_{i,1},\ldots,x_{i,t}$ the \emph{partners} of $D_i$, and $y_{i,j}$ the \emph{attachment vertex} of $x_{i,j}$. Only the case $t=2$ is used below. In that case, each $D_i$ has partners $x_{i,1},x_{i,2}$ and attachment vertices $y_{i,1},y_{i,2}$, with $y_{i,1}\ne y_{i,2}$ whenever $|D_i|\ge2$.

Let $V(G) = R \dd S$. An \textit{$S$-ended path cover} of $R$ is a collection of pairwise vertex-disjoint paths that each have both ends in $S$ and at least one vertex in $R$, such that every vertex of $R$ lies on one of the paths. Let $Z$ denote the set of internal vertices of these paths that lie in $S$.

\begin{lemma}\label{lem:pathcover}
Let $G$ be a $3$-tough graph, and let $V(G)=R\dd S$, where $R\ne\emptyset$ and $|S|>\alpha(G[R])$. If $G[R]$ is $(P_3\cup P_1)$-free, then there is an $S$-ended path cover $Q_1,\ldots,Q_p$ of $R$ whose set $Z\subseteq S$ of internal vertices in $S$ satisfies $p+|Z|\le\alpha(G[R])$.
\end{lemma}

\begin{proof}
Write $H=G[R]$. When $\alpha(H)\le5$, we make $S$ a clique and use a Hamilton cycle of the resulting graph. Its maximal $R$-segments yield the required paths after the unnecessary vertices of the intervening $S$-segments are deleted. When $\alpha(H)\ge6$, we either use Hamiltonian-connectedness of $H$ or choose a minimum set $T$ satisfying $c(H-T)\ge\max\{2,|T|\}$. In the latter case, the forbidden induced subgraph forces the components of $H-T$ to be cliques and forces $T$ to be complete to $R\setminus T$. Lemma~\ref{lem:partners} then supplies the attachments to $S$.

Suppose first that $\alpha(H) \le 5$. Add edges between every pair of vertices in $S$, so that $G[S]$ is a clique, and call the resulting graph $G^+$. If $G$ is not complete, then $\kappa(G^+)\ge\kappa(G)\ge2\tau(G)\ge6$ and $\alpha(G^+)\le\alpha(H)+1\le6$. If $G$ is complete, then $G^+$ is complete and $\kappa(G^+)=|V(G)|-1\ge1=\alpha(G^+)$.

Either way, we may apply Lemma \ref{lem:matching} with an empty matching to obtain that $G^+$ is Hamiltonian. Choose a Hamilton cycle of $G^+$ that has the smallest number of maximal $R$-segments, say $q$ of them, and orient this cycle. The first vertices of the $R$-segments must form an independent set in $H$. Otherwise, if there were an edge between two first vertices, taking that edge along with the edge joining their predecessors in the clique $S$ and deleting the edges between the two first vertices and their predecessors would create a new Hamilton cycle with fewer maximal $R$-segments. Thus $q \le \alpha(H)$. Also note that this Hamilton cycle will have $q$ intervening maximal $S$-segments between the $q$ maximal $R$-segments. 

Since $|S|>\alpha(H)\ge q$, at least one maximal $S$-segment contains two or more vertices. From every non-singleton maximal $S$-segment, retain only its first and last vertices; retain a singleton maximal $S$-segment as one internal vertex. Then delete every edge whose two ends lie in $S$. What remains is a collection of pairwise vertex-disjoint paths in $G$, each with both ends in $S$, and these paths cover $R$. If $p$ maximal $S$-segments are non-singleton, then the other $q-p$ maximal $S$-segments are singletons, and these are exactly the internal vertices in $Z$. Hence $p+|Z|=q\le\alpha(H)$.

Now suppose that $\alpha(H)\ge6$. First suppose that $\tau(H)>1$. Then Lemma~\ref{lem:hc} shows that $H$ is Hamiltonian-connected. Since $|R|,|S|\ge2$ and $G$ is $2$-connected, there are two independent edges between $R$ and $S$: otherwise all edges between the two sets have a common endvertex, whose deletion disconnects $G$. Let their ends in $R$ be $u$ and $v$. A spanning $uv$-path of $H$, together with these two edges, is the required path cover. 

Suppose $\tau(H)\le1$. By the definition of toughness, there is a set $T$ for which $c(H-T)\ge\max\{2,|T|\}$. Choose such a set $T\subseteq V(H)$ with minimum cardinality, and set $h=c(H-T)\ge\max\{2,|T|\}$. 
Set $k=|T|$, and let $D_1, \dots, D_h$ be the components of $H - T$. We do allow $T = \emptyset$. This happens exactly when $H$ is disconnected.

Since $H - T$ is disconnected and $(P_3 \cup P_1)$-free, each $D_i$ is a clique; any induced $P_3$ in one component along with a single vertex from another would induce the forbidden graph. Note that $6 \le \alpha(H) \le h + k \le 2h$, so $h \ge 3$. The minimality of $T$ implies that every vertex $u\in T$ has neighbors in at least two components of $H-T$; otherwise $T\setminus\{u\}$ is a smaller set which still satisfies the defining inequality. We claim that $T$ is complete to $R\setminus T$.
This is vacuous when $T=\emptyset$. Otherwise fix $u\in T$, and choose neighbors $x\in D_i$ and $y\in D_j$ in two distinct components. Then $xuy$ is an induced $P_3$. Since $h\ge3$, every vertex of a third component must be adjacent to $u$, or it would be an isolated vertex from this $P_3$. Choose a neighbor $z$ of $u$ in such a third component. Now $xuz$ is an induced $P_3$, so every vertex of $D_j$ is adjacent to $u$; similarly, $yuz$ shows that every vertex of $D_i$ is adjacent to $u$. Finally, using one neighbor from $D_i$ and one from $D_j$ shows that $u$ is complete to every remaining component. Thus $u$ is complete to $R\setminus T$, proving the claim. 

Since $G$ is $2$-tough and $S\cup T$ is a cutset of $G$, Lemma~\ref{lem:partners} with $t=2$ gives partners $x_{i,1},x_{i,2}\in S\cup T$ and attachment vertices $y_{i,1},y_{i,2}\in D_i$ of each $D_i$, where all $2h$ partners are distinct and $y_{i,1}\ne y_{i,2}$ whenever $|D_i|\ge2$. At most $k$ of the partners lie in $T$. Write $T=\{u_1,\ldots,u_k\}$.

If $h>k$, choose $k+1$ components such that every component with a partner in $T$ is chosen, and, if $k \ge 1$, such that two distinct chosen components have partners in $S$. Such a choice is possible: if $k=0$ then all partners lie in $S$. If $k \ge 1$, the chosen components have $2k+2$ partners, at most $k$ of which are in $T$. Hence there are at least $k+2$ partners in $S$, giving that at least two distinct components have partners in $S$. Relabel the components, and if necessary exchange the indices $1$ and $2$ of the partners and attachment vertices of a component, so that the chosen components are $D_1,\ldots,D_{k+1}$ and $x_{1,1},x_{k+1,2}\in S$. For $1\le i\le k+1$, let $P_i$ be a spanning path of the clique $G[D_i]$, chosen to begin at $y_{1,1}$ if $i=1$ and to end at $y_{k+1,2}$ if $i=k+1$. If $k=0$, then $x_{1,1}y_{1,1}P_1y_{1,2}x_{1,2}$ is a path covering $D_1$. If $k\ge1$, then by this claim, each $u_i$ is adjacent to the last vertex of $P_i$ and to the first vertex of $P_{i+1}$, so
\[
x_{1,1}y_{1,1}P_1u_1P_2u_2\cdots u_kP_{k+1}y_{k+1,2}x_{k+1,2}
\]
is a path whose internal vertices are exactly the vertices of $D_1\cup\cdots\cup D_{k+1}\cup T$. Every unchosen component $D_i$ has no partner in $T$, so $x_{i,1},x_{i,2}\in S$, and we cover it by the path $x_{i,1}y_{i,1}P_iy_{i,2}x_{i,2}$, where $P_i$ is a spanning $y_{i,1}y_{i,2}$-path of $G[D_i]$. Since all partners are distinct, these $h-k$ paths are pairwise vertex-disjoint. We obtain $p=h-k\le h\le\alpha(H)$ and $Z=\emptyset$. 

Finally, suppose that $h=k\ge3$. At least $h$ partners are in $S$, and each component has only two partners, so two distinct components have partners in $S$. Relabel as before so that $x_{1,1},x_{h,2}\in S$, and for $1\le i\le h$ let $P_i$ be a spanning path of $G[D_i]$, beginning at $y_{1,1}$ if $i=1$ and ending at $y_{h,2}$ if $i=h$. If some $D_j$ is nontrivial, use the claim to insert $u_h$ between two consecutive vertices of $P_j$; denote the resulting path by $P_j'$. Replace $P_j$ by $P_j'$ in the concatenation
\[
x_{1,1}y_{1,1}P_1u_1P_2u_2\cdots u_{h-1}P_hy_{h,2}x_{h,2}.
\]
This gives a spanning path of $H$ whose ends have distinct neighbors in $S$.
If every component is a singleton but $G[T]$ contains an edge, relabel $T$ so that $u_{h-1}u_h$ is such an edge, and take
\[
x_{1,1}y_{1,1}P_1u_1P_2u_2\cdots u_{h-2}P_{h-1}u_{h-1}u_hP_hy_{h,2}x_{h,2}.
\]
In both cases we obtain one spanning path of $H$ attached to two distinct vertices of $S$, so $p=1$ and $Z=\emptyset$.

The remaining case has every $D_i$ a singleton and $G[T]$ edgeless. By the claim, $H=K_{h,h}$ with parts $T$ and $R\setminus T$. Fix either part $U$. Deleting the opposite part together with $N_G(U)\cap S$ leaves the $h$ vertices of $U$ in distinct components. Since $G$ is $3$-tough, $h+|N_G(U)\cap S|\ge3h$, and hence $|N_G(U)\cap S|\ge2h$. Apply this to both parts and choose distinct vertices of $S$, one adjacent to each part. Choose one neighbor of each of these two vertices in the corresponding part. Since the two chosen neighbors lie in opposite parts, $K_{h,h}$ has a spanning path between them. Adding the two attachment edges gives the required $S$-ended path cover with one path and $Z=\emptyset$.
\end{proof}

The next lemma is the attachment step used to bound the orders of complete multipartite subgraphs.

\begin{lemma}\label{lem:absorb}
Let $G$ be a $3$-tough graph with $\alpha(G)\ge2$. Suppose that $B\subseteq V(G)$ induces a complete multipartite graph and $|B|\ge4\alpha(G)$. Set $S=B\cup\{x\in\overline B:d_G(x,B)\ge\alpha(G)+1\}$ and $R=\overline S$. If $G[R]$ is $(P_3\cup P_1)$-free, then $G$ is Hamiltonian.
\end{lemma}

Lemma~\ref{lem:pathcover} will cover $R$ by paths whose total path-and-internal-$S$ cost is at most $\alpha(G)$. We attach every path end in $S\setminus B$ to $B$, so the resulting paths have both ends in $B$. We then replace these paths by a matching on the remaining complete multipartite graph, apply Lemma~\ref{lem:matching}, expand the matching edges back to the paths, and use Lemma~\ref{lem:insert} for the vertices still uncovered.

\begin{proof}
Every part of $G[B]$ has at most $\alpha(G)$ vertices. If $R=\emptyset$, then $\kappa(G[B])\ge |B|-\alpha(G)\ge\alpha(G[B])$, and Lemma~\ref{lem:matching} gives a Hamilton cycle of $G[B]$. Every vertex of $\overline B$ then has at least $\alpha(G)+1$ neighbors in $B$. Insert these vertices one at a time by Lemma~\ref{lem:insert}; the current cycle always contains all of $B$. Thus assume that $R\ne\emptyset$.

We may apply Lemma~\ref{lem:pathcover}, since $|S|\ge |B|\ge4\alpha(G)>\alpha(G)\ge\alpha(G[R])$. Thus there is an $S$-ended path cover $Q_1,\ldots,Q_p$ of $R$ whose set $Z\subseteq S$ of internal vertices in $S$ satisfies $p+|Z|\le\alpha(G[R])\le\alpha(G)$.

Set $B_0=B\setminus Z$, the vertices of $B$ not used as internal vertices of some $Q_i$. Let $q$ be the number of path ends already in $B_0$. There are $2p-q$ remaining path ends, all in $S\setminus B$. Each such end $u$ has $|N_G(u)\cap B_0|\ge\alpha(G)+1-|Z\cap B|\ge p+1$ neighbors in $B_0$.

Give each vertex of $B_0$ capacity $2$, except that a vertex already serving as a path end has one unit of capacity occupied. We attach every remaining path end to a neighbor in $B_0$ without exceeding these capacities. To justify this, let $U$ be any nonempty set of remaining path ends. The total available capacity in its neighborhood is at least $2|N_G(U)\cap B_0|-q\ge2(p+1)-q>2p-q\ge |U|$. Hall's theorem, with each capacity represented by that many copies of the corresponding vertex, gives all the attachments.

The union of the paths and attachment edges has maximum degree two. Its components are paths with ends in $B_0$ and possibly cycles. The sum of the degrees at vertices of $B_0$ in this union is $2p$, so at most $p$ vertices of $B_0$ have degree two.

Suppose a cycle occurs. It contains an attachment edge $ub$, where $u$ is an original path end outside $B$. By the preceding neighborhood bound, $u$ has a neighbor $b'\in B_0$ of degree at most one in the current union. Replace $ub$ by $ub'$. This opens the cycle and either joins it to a path or makes it into a path ending at the previously unused vertex $b'$. No new cycle is created. Repeating this operation leaves a family $Q'_1,\ldots,Q'_r$ of pairwise vertex-disjoint paths, all with ends in $B_0$. Each $Q'_j$ contains at least one original path $Q_i$, so $1\le r\le p$.

At most $2p$ vertices of $B_0$ belong to these paths. Therefore, if $I$ is the set of vertices of $B$ internal to the paths $Q'_j$, then $|I|\le |Z\cap B|+2p-2r$. Since $p+|Z|\le\alpha(G)$,
\begin{equation}\label{eq:remainingB}
|B\setminus I|\ge4\alpha(G)-|Z|-2p+2r\ge2\alpha(G)+2r.
\end{equation}
Add to $G[B\setminus I]$ an edge joining the ends of each $Q'_j$, and call the resulting matching $M$ and graph $J$. A complete multipartite graph with parts of size at most $\alpha(G)$ has connectivity at least its order minus $\alpha(G)$. Hence~\eqref{eq:remainingB} gives $\kappa(J)\ge |B\setminus I|-\alpha(G)\ge\alpha(G)+2r\ge\alpha(J)+|M|$. By Lemma~\ref{lem:matching}, $J$ has a Hamilton cycle containing $M$. Replace each edge of $M$ by its corresponding path $Q'_j$. The resulting cycle contains $B$, all of $R$, and every vertex of every $Q_i$. Each uncovered vertex belongs to $S\setminus B$ and has at least $\alpha(G)+1$ neighbors in $B$. Lemma~\ref{lem:insert} inserts the uncovered vertices one at a time.
\end{proof}

We now use Lemma~\ref{lem:absorb} to bound the size of any clique or induced complete multipartite subgraph in a non-Hamiltonian graph satisfying the hypotheses needed later.

\begin{lemma}\label{lem:large}
Let $G$ be a non-Hamiltonian $3$-tough $(P_3\cup P_2\cup P_1)$-free graph. Every clique of $G$ has at most $4\alpha(G)+1$ vertices, and every induced complete multipartite subgraph has at most $5\alpha(G)$ vertices. Consequently,
\begin{align}
|\overline{N[P]}|&\le5\alpha(G) &&\text{if }G[P]\cong P_3,\label{eq:antiP3}\\
|\overline{N[U]}|&\le\alpha(G) &&\text{if }G[U]\cong P_3\cup P_1.\label{eq:antiP31}
\end{align}
\end{lemma}

\begin{proof}
Since $G$ is non-Hamiltonian, $\alpha(G)\ge2$. Suppose $B$ induces a clique of order at least $4\alpha(G)+2$, or a complete multipartite graph of order at least $5\alpha(G)+1$. Define $S$ and $R$ as in Lemma~\ref{lem:absorb}. If $U\subseteq R$ induces $P_3\cup P_1$, then every vertex of $U$ has at most $\alpha(G)$ neighbors in $B$, so $|N_G(U)\cap B|\le4\alpha(G)$. In the clique case, at least two vertices of $B$ lie in $\overline{N[U]}$, and they form an edge. In the complete multipartite case, at least $\alpha(G)+1$ vertices of $B$ lie in $\overline{N[U]}$, and they contain an edge. Either edge gives an induced $P_3\cup P_2\cup P_1$. Thus $G[R]$ is $(P_3\cup P_1)$-free, and Lemma~\ref{lem:absorb} gives a contradiction.

If $G[P]\cong P_3$, then $G[\overline{N[P]}]$ is $(P_2\cup P_1)$-free. The complement of a $(P_2\cup P_1)$-free graph is $P_3$-free and therefore is a disjoint union of cliques; equivalently, $G[\overline{N[P]}]$ is complete multipartite. This proves~\eqref{eq:antiP3}. If $G[U]\cong P_3\cup P_1$, then $\overline{N[U]}$ is independent, proving~\eqref{eq:antiP31}.
\end{proof}

We finish the preliminaries with a simple ordering observation.

\begin{lemma}\label{lem:ordering}
Let $Q_1,\ldots,Q_h$ be pairwise vertex-disjoint paths with distinct endvertices. Mark $g$ of their $2h$ endvertices. The paths can be cyclically ordered and oriented so that exactly $\max\{0,h-g\}$ consecutive pairs of endvertices are both unmarked.
\end{lemma}

\begin{proof}
First ignore the paths with exactly one marked end. Let $h_2$ and $h_0$ be the numbers of remaining paths with two marked ends and with two unmarked ends, respectively. Alternate these two types for as long as possible. The resulting cyclic order has exactly $\max\{0,h_0-h_2\}$ joins whose two incident ends are unmarked. Now insert each path with exactly one marked end into an existing join and orient it so that the number of unmarked--unmarked joins is unchanged. This is possible for a join with zero, one, or two marked ends. If every path has exactly one marked end, simply orient all paths consistently. Since $h-g=h_0-h_2$, the required number is $\max\{0,h-g\}$.
\end{proof}

\section{Proof of Theorem~\ref{thm:main}}\label{sec:proof}

Suppose to the contrary that $G$ is a non-Hamiltonian $14$-tough $\F$-free graph on $n\ge3$ vertices. We will separate the low-degree vertices from the remaining vertices. Claims~\ref{cl:miss} and~\ref{cl:cliquecut} control proper cutsets whose complementary components are cliques. We then show in Claim~\ref{cl:low} that the low-degree vertices induce either a clique or an independent set, and in Claim~\ref{cl:core} that the remaining vertices induce a highly connected graph. The final step routes the low-degree vertices through disjoint paths and absorbs those paths into a Hamilton cycle of the highly connected graph.

By Lemma~\ref{lem:degree}, there is a vertex $v_{\min}$ with $d(v_{\min})=\delta(G)\le\lfloor n/15\rfloor-1$. Since $G$ is noncomplete, any vertex cut that disconnects $G$ has at least $28$ vertices, and hence $\delta(G)\ge\kappa(G)\ge28$. Also $\alpha(G)\ge2$. If $I$ is a maximum independent set, then deleting $\overline I$ leaves the $|I|$ vertices of $I$ in distinct components. Thus $14$-toughness gives $n-|I|\ge14|I|$, and hence $\alpha(G)\le\lfloor n/15\rfloor$. In particular, $\lfloor n/15\rfloor\ge29$.

Call a cutset $S$ proper if every component of $G-S$ is complete and every vertex of $S$ has neighbors in at least two components. Whenever $S$ is proper, write $D_1,\ldots,D_h$ for the vertex sets of the components of $G-S$ and set $D=\overline S$. Choosing one vertex from each component of $G-S$ gives an independent set, so $h\le\alpha(G)\le\lfloor n/15\rfloor$. By $14$-toughness, $14h\le |S|=n-|D|$.

\begin{claim}\label{cl:miss}
Suppose $S$ is proper, $h\ge4$, and at least three components of $G-S$ are nontrivial. For $s\in S$, at most one component contains two or more nonneighbors of $s$. If such a component exists, $s$ has at most one nonneighbor in all other components combined. In particular, $|D\setminus N(s)|\le4\lfloor n/15\rfloor+2$. If $v_{\min}\in D$, then every $s\in S\setminus N(v_{\min})$ satisfies $|D\setminus N(s)|\le\lfloor n/15\rfloor+1$.
\end{claim}

\begin{proof}
Suppose two components, say $D_1$ and $D_2$, each contain at least two nonneighbors of $s$. If $s$ has a neighbor in $D_1$, then we obtain a $P_3$ in $D_1\cup\{s\}$ and a $P_2$ among the nonneighbors of $s$ in $D_2$, which forces $s$ to be complete to every $D_j$ with $j\ge3$. Neighbors of $s$ in $D_3$ and $D_4$ then give a $P_3$ centered at $s$, while an edge among the nonneighbors of $s$ in $D_1$ and a nonneighbor of $s$ in $D_2$ complete the forbidden graph. The same argument applies if $s$ has a neighbor in $D_2$. If $s$ is anticomplete to both $D_1$ and $D_2$, properness supplies neighbors of $s$ in two other components, which gives the same contradiction. Thus at most one component contains two or more nonneighbors of $s$.

Now suppose $D_1$ contains at least two nonneighbors of $s$, and $s$ has a nonneighbor in each of two components $D_j$ and $D_k$, with $j,k\ne1$. By the preceding paragraph, $D_1$ is the only component that can contain two nonneighbors of $s$. Thus, if $D_j$ is nontrivial, it contains both a neighbor and a nonneighbor of $s$, which together with $s$ induce a $P_3$. Two nonneighbors of $s$ in the clique $D_1$ form an edge, and a nonneighbor of $s$ in $D_k$ supplies the isolated vertex of an induced $\F$. Therefore $D_j$ and $D_k$ must be singletons. Moreover, every nontrivial component other than $D_1$ is complete to $s$: if such a component contained a nonneighbor of $s$, then it would also contain a neighbor of $s$, and the resulting induced $P_3$, an edge among the nonneighbors in $D_1$, and the singleton $D_j$ would induce $\F$. There are at least two nontrivial components other than $D_1$ by assumption. Neighbors of $s$ in two of them, together with $s$, an edge among the nonneighbors of $s$ in $D_1$, and the singleton nonneighbor in $D_j$, again induce $\F$. This proves the stronger assertion. By Lemma~\ref{lem:large} and $h\le\lfloor n/15\rfloor$, we have $|D\setminus N(s)|\le\max\{h,\max_i|D_i|+1\}\le4\lfloor n/15\rfloor+2$.

Now suppose $v_{\min} \in D_1$ and $s\notin N(v_{\min})$. We have $|D_1|\le d(v_{\min})+1 \le \lfloor n/15\rfloor$. If no component contains two or more nonneighbors of $s$, then $s$ misses at most $h\le \lfloor n/15\rfloor$ vertices of $D$. If $D_1$ contains at least two nonneighbors of $s$, then by the first part of the claim $s$ has at most one nonneighbor outside $D_1$, so it misses at most $|D_1|+1\le \lfloor n/15\rfloor+1$ vertices. Finally, suppose some $D_i$ with $i\ne1$ contains at least two nonneighbors of $s$. Then $v_{\min}$ is the unique nonneighbor of $s$ outside $D_i$. Since $h\ge4$, two components other than $D_1$ and $D_i$ supply the ends of a $P_3$ centered at $s$, and two nonneighbors of $s$ in $D_i$ together with $v_{\min}$ complete an induced $\F$. This proves the second bound.
\end{proof}

\begin{figure}[ht]
\centering
\begin{tikzpicture}[scale=.80,transform shape,every node/.style={font=\small},node distance=7mm and 8mm]
\node[circle,draw] (x11) {$x_{i,1}$};
\node[circle,draw,right=of x11] (y11) {$y_{i,1}$};
\node[draw,rounded corners,right=of y11,minimum width=18mm] (Pi) {$P_i$};
\node[circle,draw,right=of Pi] (y12) {$y_{i,2}$};
\node[circle,draw,right=of y12] (x12) {$x_{i,2}$};
\node[circle,draw,right=of x12] (z) {$z_i$};
\node[circle,draw,right=of z] (x21) {$x_{i+1,1}$};
\node[circle,draw,right=of x21] (y21) {$y_{i+1,1}$};
\node[draw,rounded corners,right=of y21,minimum width=18mm] (Pj) {$P_{i+1}$};
\draw (x11)--(y11)--(Pi)--(y12)--(x12)--(z)--(x21)--(y21)--(Pj);
\node[below=3mm of Pi] {$D_i$};
\node[below=3mm of Pj] {$D_{i+1}$};
\node[above=3mm of z] {connector in $D$};
\end{tikzpicture}
\caption{One join in the cyclic construction. The path $P_i$ spans the vertices of $D_i$ left after the connector vertices are removed.}
\label{fig:joining}
\end{figure}
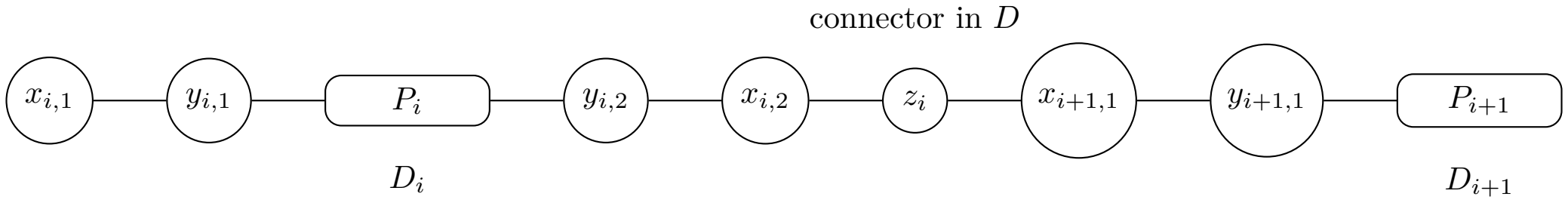

We describe a joining construction used below. Let $S$ be a proper cutset. Since $G$ is $2$-tough, Lemma~\ref{lem:partners} with $t=2$ gives partners $x_{i,1},x_{i,2}\in S$ and attachment vertices $y_{i,1},y_{i,2}\in D_i$ of each $D_i$, where all $2h$ partners are distinct and $y_{i,1}\ne y_{i,2}$ whenever $|D_i|\ge2$. If every two distinct vertices $s,s'\in S$ satisfy $|N(s)\cap N(s')\cap D|>3h$, we can choose distinct vertices $z_i\in N(x_{i,2})\cap N(x_{i+1,1})\cap D$ (where $x_{h+1,1}=x_{1,1}$) that avoid all attachment vertices. At each choice, the $2h$ attachment vertices and the $i-1$ previously chosen additional vertices are accounted for, so fewer than $3h$ vertices are forbidden. Let $Z_0=\{z_1,\ldots,z_h\}$, and let $P_i$ be a spanning $y_{i,1}y_{i,2}$-path of the clique $G[D_i\setminus Z_0]$. For a singleton component, this is the one-vertex path. Joining $x_{i,2}$ to $x_{i+1,1}$ through $z_i$ for every $i$ (indices modulo $h$) produces a cycle containing every vertex of $D$; see Figure~\ref{fig:joining}. If every vertex of $S$ has at least $\lfloor n/15\rfloor$ neighbors in $D$, Lemma~\ref{lem:insert} extends this cycle to a Hamilton cycle of $G$.

\begin{claim}\label{cl:cliquecut}
If $G-X$ is a disjoint union of at least three cliques, at least two of which are nontrivial, then $|\overline X|\le10\lfloor n/15\rfloor$.
\end{claim}

\begin{proof}
First suppose $X=S$ is proper and $|D|>10\lfloor n/15\rfloor$. If $h=3$, then Lemma~\ref{lem:large} gives $|D_i|>10\lfloor n/15\rfloor-2(4\lfloor n/15\rfloor+1)=2\lfloor n/15\rfloor-2\ge\lfloor n/15\rfloor$ for every $i$. Hence every vertex of $D$ has degree at least $\lfloor n/15\rfloor$. We claim that every $s\in S$ also has at least $\lfloor n/15\rfloor$ neighbors in $D$. Otherwise $d(s,D)<\lfloor n/15\rfloor$. Since $S$ is proper, $s$ has a neighbor in some component, say $D_1$; because $|D_1|>2\lfloor n/15\rfloor-2>d(s,D)$, it also has a nonneighbor in $D_1$, so these two vertices and $s$ induce a $P_3$. Each of $D_2$ and $D_3$ contains more than $\lfloor n/15\rfloor$ vertices, while $s$ has fewer than $\lfloor n/15\rfloor$ neighbors in all of $D$, so two nonneighbors in one of these cliques give the $P_2$ and a nonneighbor in the other gives the $P_1$. This induces $\F$, a contradiction. Therefore $\delta(G)\ge \lfloor n/15\rfloor$, contrary to $d(v_{\min})\le\lfloor n/15\rfloor-1$.

Suppose $h\ge4$. If at most two components are nontrivial, then $|D|\le2(4\lfloor n/15\rfloor+1)+(h-2)\le9\lfloor n/15\rfloor$, a contradiction. Claim~\ref{cl:miss} therefore applies. For distinct $s,s'\in S$, we have $|N(s)\cap N(s')\cap D|\ge |D|-8\lfloor n/15\rfloor-4$.
It is enough to show that $|D| - 8\lfloor n/15\rfloor - 4 - 3h > 0$.
Using $n<15(\lfloor n/15\rfloor+1)$ and $14h\le n-|D|$,
\[
\begin{split}
14(|D| -8\lfloor n/15\rfloor-4-3h)
&\ge 14|D| - 112\lfloor n/15\rfloor - 56 - 3(14h)\\
&\ge17|D| -112\lfloor n/15\rfloor-3n-56\\
&> 17(10\lfloor n/15\rfloor) - 112\lfloor n/15\rfloor - 3(15\lfloor n/15\rfloor + 15) -56\\
&=13\lfloor n/15\rfloor-101>0.
\end{split}
\]
Thus the required common-neighborhood condition holds. Moreover, every vertex of $S$ has at least $|D| -4\lfloor n/15\rfloor-2>\lfloor n/15\rfloor$ neighbors in $D$. The joining construction above and Lemma~\ref{lem:insert} give a Hamilton cycle, a contradiction.

For a general $X$, repeatedly choose a vertex $x$ of the current cut that has neighbors in at most one component outside the cut and move $x$ out of the cut. If $x$ has no neighbor outside the cut, it becomes a singleton component. If $x$ has neighbors in exactly one component $D_i$, then $x$ is complete to $D_i$. Indeed, otherwise a neighbor and a nonneighbor of $x$ in the clique $D_i$ form an induced $P_3$ with $x$; another nontrivial component supplies the $P_2$, and a third component supplies the $P_1$. Thus moving $x$ into $D_i$ preserves the property that every component is a clique. The number of components never decreases, and the two original nontrivial components remain nontrivial. The process terminates with a proper cutset and never decreases the number of vertices outside the cut. The proper-cut case therefore proves the claim.
\end{proof}

Define $L=\{x\in V(G):d(x)<3\lfloor n/15\rfloor\}$.
By the bound on $d(v_{\min})$ above, $v_{\min}\in L$.

\begin{claim}\label{cl:low}
The graph $G[L]$ is complete or edgeless. In either case, $|L|\le \lfloor n/15\rfloor$.
\end{claim}

\begin{proof}
We show that no three vertices $v_{\min},v_1,v_2$, with $v_1,v_2\in L\setminus\{v_{\min}\}$ distinct, induce $P_3$ or $P_2\cup P_1$. Their degree sum is at most $7\lfloor n/15\rfloor-3$. If the triple contains an edge,~\eqref{eq:anti} gives $|\overline{N[\{v_{\min},v_1,v_2\}]}|\ge n-7\lfloor n/15\rfloor+2\ge8\lfloor n/15\rfloor+2$. This excludes $P_3$ by~\eqref{eq:antiP3}.

Suppose $J=\{v_{\min},v_1,v_2\}$ induces $P_2\cup P_1$. Deleting $N(J)$ leaves $J\cup\overline{N[J]}$. The graph $G[\overline{N[J]}]$ is $P_3$-free, so every component of $G[J\cup\overline{N[J]}]$ is a clique. The edge of $G[J]$ is one nontrivial component. Moreover, $|\overline{N[J]}|>\lfloor n/15\rfloor\ge\alpha(G)$, so $G[\overline{N[J]}]$ contains an edge and hence supplies a second nontrivial component. Thus $G[J\cup\overline{N[J]}]$ has at least three components and at least two nontrivial components. Normalize this cut as in Claim~\ref{cl:cliquecut}, obtaining a proper cutset $S$. With the notation above, we have
\begin{equation}\label{eq:lowcut}
|D|\ge n-7\lfloor n/15\rfloor+5\ge8\lfloor n/15\rfloor+5,\qquad |S|\le7\lfloor n/15\rfloor-5.
\end{equation}
Let $D_1$ contain $v_{\min}$, and let $D_2$ contain the other component of $G[J]$. These components remain distinct throughout normalization. Since each is a clique, $|D_1|\le\lfloor n/15\rfloor$ and $|D_2|\le3\lfloor n/15\rfloor$. If $h=3$, Lemma~\ref{lem:large} and these two bounds give $|D|\le8\lfloor n/15\rfloor+1$, contrary to~\eqref{eq:lowcut}. Thus $h\ge4$.

There are at least three nontrivial components. Indeed, if $D_1$ is nontrivial and there are at most two nontrivial components, then $|D| \le \lfloor n/15\rfloor+(4\lfloor n/15\rfloor+1)+(h-2)\le6\lfloor n/15\rfloor-1$. If $D_1$ is a singleton, then $v_{\min}$ is the isolated vertex of $G[J]$, so $D_2$ is nontrivial. In this case at most two nontrivial components would give $|D|\le1+3\lfloor n/15\rfloor+(4\lfloor n/15\rfloor+1)+(h-3)\le8\lfloor n/15\rfloor-1$.
Both conclusions contradict~\eqref{eq:lowcut}.

Set $S_0=S\setminus N(v_{\min})$. Claim~\ref{cl:miss} gives
\begin{equation}\label{eq:goodbounds}
|D\setminus N(s)|\le4\lfloor n/15\rfloor+2\quad(s\in S),\qquad
|D\setminus N(s)|\le \lfloor n/15\rfloor+1\quad(s\in S_0),
\end{equation}
and $|S\setminus S_0|\le \lfloor n/15\rfloor-1$.

Suppose first that $|S_0|<h$. Then $|S|\le \lfloor n/15\rfloor+h-2\le2\lfloor n/15\rfloor-2$, and hence $|D| \ge13\lfloor n/15\rfloor+2$. Every two distinct vertices of $S$ have at least $|D|-8\lfloor n/15\rfloor-4\ge5\lfloor n/15\rfloor-2>3h$ common neighbors in $D$. Every vertex of $S$ also has more than $\lfloor n/15\rfloor$ neighbors in $D$. Thus the joining construction above and Lemma~\ref{lem:insert} give a Hamilton cycle.

We may therefore assume that $|S_0|\ge h$. If at least one of $s,s'\in S$ belongs to $S_0$, then~\eqref{eq:lowcut} and~\eqref{eq:goodbounds} give $|N(s)\cap N(s')\cap D|\ge |D|-5\lfloor n/15\rfloor-3\ge3\lfloor n/15\rfloor+2>4h$, where the last inequality follows from $14h\le |S|\le7\lfloor n/15\rfloor-5$.

Since $G$ is $2$-tough, Lemma~\ref{lem:partners} with $t=2$ gives partners $x_{i,1},x_{i,2}\in S$ and attachment vertices $y_{i,1},y_{i,2}\in D_i$ of each $D_i$, where all $2h$ partners are distinct and $y_{i,1}\ne y_{i,2}$ whenever $|D_i|\ge2$. Mark a partner if it belongs to $S_0$, and let $g$ be the number of marked partners. Apply Lemma~\ref{lem:ordering} to the component paths, whose ends are the partners $x_{i,1},x_{i,2}$. After relabeling the components, and exchanging the indices $1$ and $2$ of the partners and attachment vertices of a component where necessary, the cyclic order is $D_1,\ldots,D_h$, the join following $D_i$ is between $x_{i,2}$ and $x_{i+1,1}$ (where indices are taken modulo $h$), and exactly $\max\{0,h-g\}$ of these joins have two unmarked partners. If $h>g$, then $S_0$ contains at least $|S_0|-g\ge h-g$ vertices that are not partners. Assign one distinct such vertex $w_i$ to each unmarked--unmarked join.

For a join with at least one marked partner, use a two-edge path $x_{i,2}z_ix_{i+1,1}$ with $z_i\in D$. For a join with two unmarked partners, use a four-edge path $x_{i,2}z_iw_iz_i'x_{i+1,1}$ with $z_i,z_i'\in D$.
In each case, every two consecutive vertices of $S$ on the join include a vertex of $S_0$, so all common-neighborhood choices are covered by the preceding common-neighborhood bound. At most $2h$ connector vertices in $D$ are needed. They can be chosen distinct and avoiding the at most $2h$ attachment vertices, since fewer than $4h$ vertices are forbidden at each step. Let $Z_0$ be the set of connector vertices, and let $P_i$ be a spanning $y_{i,1}y_{i,2}$-path of the clique $G[D_i\setminus Z_0]$. The cycle from Figure~\ref{fig:joining} in which each segment $x_{i,2}z_ix_{i+1,1}$ at an unmarked--unmarked join is replaced by $x_{i,2}z_iw_iz_i'x_{i+1,1}$ contains all of $D$.

Finally, every uncovered vertex of $S$ has at least $|D| -4\lfloor n/15\rfloor-2\ge4\lfloor n/15\rfloor+3>\lfloor n/15\rfloor$ neighbors in $D$. Lemma~\ref{lem:insert} gives a Hamilton cycle, again a contradiction. Thus the triple cannot induce $P_2\cup P_1$.

It follows that $N(v_{\min})\cap L$ is a clique and $L\setminus N[v_{\min}]$ is independent. These two sets cannot both be nonempty: a vertex from each, together with $v_{\min}$, induces $P_3$ if the two vertices are adjacent and $P_2\cup P_1$ otherwise. Therefore $G[L]$ is complete or edgeless. In the complete case, $|L|\le d(v_{\min})+1\le \lfloor n/15\rfloor$; in the edgeless case, $|L|\le\alpha(G)\le \lfloor n/15\rfloor$.
\end{proof}

Set $p=1$ if $G[L]$ is complete, and set $p=|L|$ if $G[L]$ is edgeless and $|L|\ge2$. Since $v_{\min}\in L$, the first case applies when $|L|=1$.

\begin{claim}\label{cl:core}
We have $\kappa(G[\overline{L}])\ge \lfloor n/15\rfloor+p$.
\end{claim}

\begin{proof}
Suppose otherwise. Since $|\overline{L}|\ge14\lfloor n/15\rfloor$, there is a cutset $W\subseteq\overline{L}$ with $|W|\le \lfloor n/15\rfloor+p-1$. Let $Q_1,\ldots,Q_m$, $m\ge2$, be the vertex sets of the components of $G[\overline{L}]-W$, and set $T_i=Q_i\setminus N(v_{\min})$.
We first show that every $T_i$ is nonempty and contains an edge.

Suppose $G[L]$ is complete. Then $|W|\le \lfloor n/15\rfloor$ and $L\setminus\{v_{\min}\}\subseteq N(v_{\min})$. If $T_i=\emptyset$, then $Q_i\subseteq N(v_{\min})$. Since $G[L]$ is complete, $v_{\min}$ is adjacent to every vertex of $L\setminus\{v_{\min}\}$. Hence, for $x\in Q_i$, the vertices of $(Q_i\setminus\{x\})\cup L$ account for at most $d(v_{\min})$ possible neighbors of $x$, and all remaining neighbors of $x$ lie in $W$. Therefore $d(x)\le |W|+d(v_{\min})\le2\lfloor n/15\rfloor-1$, contrary to $x\in\overline{L}$. For $x\in T_i$, all its neighbors outside $T_i$ belong to $W\cup N(v_{\min})$. Hence $d_G(x,T_i)\ge3\lfloor n/15\rfloor-|W|-d(v_{\min})\ge\lfloor n/15\rfloor+1$, so $T_i$ contains an edge.

Suppose now that $G[L]$ is edgeless and $|L|\ge2$. We have $|W|\le\lfloor n/15\rfloor+|L|-1\le2\lfloor n/15\rfloor-1$.
If $T_i=\emptyset$, take $x\in Q_i\subseteq N(v_{\min})$. The set $Q_i\setminus\{x\}$ has at most $d(v_{\min})-1$ vertices, every neighbor of $x$ in $\overline{L}\setminus Q_i$ lies in $W$, and $x$ has at most $|L|$ neighbors in $L$. Thus $d(x)\le |W|+|L|+d(v_{\min})-1\le4\lfloor n/15\rfloor-3$.
If $x$ has at most one neighbor in $L$, then $(Q_i\setminus\{x\})$ together with that possible neighbor contributes at most $d(v_{\min})$ vertices, so $d(x)\le |W|+d(v_{\min})\le3\lfloor n/15\rfloor-2$, a contradiction. Otherwise choose a neighbor $u\in L\setminus\{v_{\min}\}$ of $x$. The vertices $v_{\min},x,u$ induce $P_3$, and~\eqref{eq:anti} gives $|\overline{N[\{v_{\min},x,u\}]}|\ge n-8\lfloor n/15\rfloor+6>5\lfloor n/15\rfloor$, contrary to~\eqref{eq:antiP3}. Therefore $T_i\ne\emptyset$.

If $x$ is isolated in $G[T_i]$, then every neighbor of $x$ outside $L$ lies in $W\cup N(v_{\min})$. Since $x\notin N(v_{\min})$, this gives $d(x)\le |W|+d(v_{\min})+(|L|-1)\le4\lfloor n/15\rfloor-3$.
If $x$ has at most one neighbor in $L$, then $d(x)\le |W|+d(v_{\min})+1\le3\lfloor n/15\rfloor-1$, a contradiction. Thus $x$ has two distinct neighbors $u,z\in L$. Since $x\notin N(v_{\min})$ and $L$ is independent, the vertices $v_{\min},u,x,z$ induce $P_3\cup P_1$. Their degree sum is at most $11\lfloor n/15\rfloor-6$, so $|\overline{N[\{v_{\min},u,x,z\}]}|\ge n-11\lfloor n/15\rfloor+6>\lfloor n/15\rfloor$, contrary to~\eqref{eq:antiP31}. Thus $G[T_i]$ has no isolated vertex and contains an edge.

For every $i$, the graph $G[T_i]$ is $P_3$-free. Otherwise an induced $P_3$ in $T_i$, an edge in another $T_j$, and the vertex $v_{\min}$ give an induced $\F$. Therefore deleting $X=W\cup N(v_{\min})\cup(L\setminus\{v_{\min}\})$ leaves the isolated vertex $v_{\min}$ and a disjoint union of cliques, with at least two nontrivial components. However, $|X|\le(\lfloor n/15\rfloor+p-1)+(\lfloor n/15\rfloor-1)+(|L|-1)\le4\lfloor n/15\rfloor-3$, and hence $|\overline X|\ge n-4\lfloor n/15\rfloor+3\ge11\lfloor n/15\rfloor+3>10\lfloor n/15\rfloor$,
contrary to Claim~\ref{cl:cliquecut}.
\end{proof}

We now complete the proof of Theorem~\ref{thm:main}. There are $p$ pairwise vertex-disjoint paths whose internal vertices partition $L$ and whose $2p$ endvertices are distinct vertices of $\overline{L}$. If $G[L]$ is a nontrivial clique, there are two independent edges between $L$ and $\overline{L}$. Indeed, otherwise all edges of the bipartite graph between $L$ and $\overline{L}$ have a common endvertex, whose deletion disconnects $G$, contrary to $2$-connectivity. Join the two ends in $L$ by a spanning path of the clique $G[L]$. If $|L|=1$, use two distinct neighbors of its unique vertex.

If $L$ is independent and $|L|\ge2$, write $L=\{u_1,\ldots,u_{|L|}\}$. Then $G-\overline{L}=G[L]$ has the $|L|\ge2$ singleton components $\{u_1\},\ldots,\{u_{|L|}\}$, so $\overline{L}$ is a cutset of $G$. Since $G$ is $2$-tough, Lemma~\ref{lem:partners} with $t=2$ gives pairwise distinct partners $x_{i,1},x_{i,2}\in\overline{L}$ of each $\{u_i\}$, with attachment vertices $y_{i,1}=y_{i,2}=u_i$. The two-edge paths $x_{i,1}u_ix_{i,2}$, $1\le i\le|L|$, are the required paths.

For each of the $p$ paths, add the edge joining its two ends to $G[\overline L]$ if that edge is not already present. Let $H$ be the graph consisting of $G[\overline{L}]$ and these additional edges, and let $M$ be the matching formed by these $p$ end-joining edges.

Adding edges does not decrease connectivity, and $\alpha(H)\le\alpha(G)\le\lfloor n/15\rfloor$. Hence Claim~\ref{cl:core} gives $\kappa(H)\ge\kappa(G[\overline{L}])\ge\lfloor n/15\rfloor+p\ge\alpha(H)+|M|$. By Lemma~\ref{lem:matching}, $H$ has a Hamilton cycle containing every edge of $M$. Replace each edge of $M$ on this cycle by its corresponding path through $L$. Since the paths are pairwise vertex-disjoint and their internal vertices partition $L$, the resulting cycle is a Hamilton cycle of $G$, the final contradiction.\hfill\qedsymbol

\section*{Acknowledgment of Use of AI}
The first draft of Theorem \ref{thm:main} and its proof was generated using ChatGPT. The authors verified every step of the proof, provided full proofs where the original gave only sketches, restructured the case analysis of Lemma 2.6, reordered the claim structure, and edited for clarity and rigor. The authors take full responsibility for the contents of the manuscript.

\end{document}